\documentclass[11pt,a4paper]{amsart}
\usepackage[T1]{fontenc}
\usepackage{lmodern}
\usepackage{amssymb}
\usepackage{microtype}
\usepackage[margin=27mm]{geometry}
\usepackage[colorlinks=true,citecolor=blue,urlcolor=black,linkcolor=black]{hyperref}
\hypersetup{
  pdftitle={There are Rudin Dowker spaces on every successor of a singular cardinal of countable cofinality},
  pdfauthor={Menachem Kojman}
}

\thanks{The author was supported by the United States--Israel Binational Science Foundation (BSF) under Grant No. 2023707}

\theoremstyle{plain}
\newtheorem{theorem}{Theorem}[section]
\newtheorem{lemma}[theorem]{Lemma}
\newtheorem{fact}[theorem]{Fact}

\newtheorem{problem}[theorem]{Problem}
\newtheorem{question}[theorem]{Question}

\newtheorem{corollary}[theorem]{Corollary}

\theoremstyle{definition}

\theoremstyle{remark}
\newtheorem{remark}[theorem]{Remark}

\DeclareMathOperator{\zfc}{\mathsf{ZFC}}

\DeclareMathOperator{\ssh}{\mathsf{SSH}}

\DeclareMathOperator{\cf}{cf}
\DeclareMathOperator{\cl}{cl}
\DeclareMathOperator{\pcf}{pcf}
\DeclareMathOperator{\tcf}{tcf}
\DeclareMathOperator{\pp}{pp}
\DeclareMathOperator{\Reg}{Reg}

\title[Dowker spaces on successors of singulars]
  {There are Rudin Dowker spaces on every successor of a singular cardinal
   of countable cofinality}
\author[M. Kojman]{Menachem Kojman}
\address{Department of Mathematics, Ben-Gurion University of the Negev,
  P.O.B. 653, Be'er Sheva, 84105 Israel}
\urladdr{https://www.math.bgu.ac.il/~kojman/}
\date{13 November 2026}

\begin{document}

\begin{abstract} 
For every pair of infinite cardinals \(\mu<\delta\) with
\(\cf(\delta)=\omega\), Eisworth, Kojman, Lambie-Hanson, and Marun constructed
a closed subspace \(X^*(\mu,\delta)\) of the Rudin space \(X(\mu,\delta)\)
that has cardinality \(\delta^+\) and is not countably paracompact~\cite{EKLM2026}.
Normality of  $X(\mu,\delta)$  makes this subspace Dowker. However, the pcf
characterization of normality \cite{EisworthKojman2026}, together with known relative consistency
results, shows that for some \(\delta\) no infinite \(\mu<\delta\) makes
\(X(\mu,\delta)\) normal. Thus the earlier argument does not give a
\(\zfc\) construction at every such successor.

We prove that \(X^*(\mu,\delta)\) is always collectionwise normal. Exact
upper bounds from pcf theory identify the  new closure points in the ultraparacompact space
\(X'(\mu,\delta)\) as the finite modifications of the diagonal. Reflection
of discrete families at these points then gives collectionwise normality.
Consequently, for every singular \(\delta=\aleph_\alpha\) of countable cofinality there
are $|\alpha|$ many pairwise non-homeomorphic Rudin Dowker spaces of cardinality \(\delta^+\) in \(\zfc\).

\end{abstract}
\maketitle

\section{Introduction}

A \emph{Dowker space} is a  normal Hausdorff space whose product with the
closed unit interval is not normal. Dowker~\cite{Dowker1951}
characterized those spaces internally as normal Hausdorff spaces that are not
countably paracompact. The first constructions of Dowker spaces used additional set-theoretic
axioms beyond $\zfc$. In 1955, M.~E.~Rudin constructed a Dowker space from a
Souslin line~\cite{Rudin1955}. For more on the rich history of the subject and a
survey of the classical constructions, see Rudin's chapter
\emph{Dowker spaces} in the \emph{Handbook of Set-Theoretic
Topology}~\cite{Rudin1984}.

The first $\zfc$ example of a Dowker space was published by Rudin in
1971~\cite{Rudin1971} and remained the only known $\zfc$ example for
over two decades. Rudin's space is a subspace of the box product of
the ordinal spaces $\omega_n+1$, $0<n<\omega$, and has cardinality
and weight
\[
  \left|\prod_{0<n<\omega}(\omega_n+1)\right|
  =(\aleph_\omega)^{\aleph_0}
\]
and character $\aleph_\omega$. Two more $\zfc$ examples appeared in
the 1990s:  Balogh's  space~\cite{Balogh1996} of cardinality continuum and Kojman and
Shelah's space ~\cite{KojmanShelah1998}, which is a closed subspace of Rudin's
space of cardinality $\aleph_{\omega+1}$ in $\zfc$, and which was  constructed
from a pcf scale.

Recently, many more $\zfc$ examples of Dowker spaces which resemble Rudin's original 
space and pcf-scale spaces which resemble 
the Kojman-Shelah scale space became available. 
The class of generalized Rudin spaces was introduced
in~\cite{Kojman2026}, where the generalization was 
replacing the sequence
$\langle\omega_n\mid 0<n<\omega\rangle$ in Rudin's construction by
a general increasing sequence $\overline \kappa=\langle \kappa_n\mid n<\omega\rangle$ 
of regular cardinals above some cardinal
$\mu$ and adjusting  Rudin's definition to the new parameters. These spaces 
are subsets of the box products of countable sequences of regular 
cardinals with no maximum and with supremum $\delta$, and have cardinality
and weight
\[
  \left|\prod_{n<\omega}(\kappa_n+1)\right|
  =\delta^{\aleph_0}
\]

and character $\delta$. These spaces are always not countably paracompact, so they are Dowker if and only if they are normal.

It was shown in \cite{Kojman2026} that  a certain pcf-theoretic condition (see \ref{EKnormality} below),
which follows from $\zfc$ for many choices of a cardinal $\mu$ and a sequence $\overline \kappa$,
implies that the resulting generalized Rudin space is indeed Dowker. These spaces
generalize Rudin's space, and we refer to them as \emph{Rudin spaces}, and when they are  Dowker, we refer to them as 
\emph{Rudin Dowker spaces}.

The topology of Rudin spaces and of their companion spaces (see \ref{spaces} below)
was  studied comprehensively
 by Eisworth, Kojman,
Lambie-Hanson and Marun in~\cite{EKLM2026}.

We quote two of the results there. 
First, the homeomorphism type of a Rudin space constructed
from  a countable sequence of regular
cardinals  with no maximum, with all entries larger than some
cardinal $\mu$, depends only on $\mu$ and
on the supremum $\delta$ of the sequence. This justifies denoting
generalized Rudin 
spaces by
\[
  X(\mu,\delta),
\]
for cardinals  $\mu<\delta$ with
$\cf(\delta)=\aleph_0$.

Second,  the scale construction   from  \cite{KojmanShelah1998} was
generalized in~\cite{EKLM2026} to give  
 a closed 
subspace  $X^*(\mu,\delta)\subseteq X(\mu,\delta)$ of cardinality $|X^*(\mu,\delta)|=\delta^+$ that is  not countably paracompact for every choice of cardinals $\mu<\delta>\cf(\delta)=\aleph_0$. 
Thus, $X^*(\mu,\delta)$ is Dowker of cardinality $\delta^+$ if and only if it is normal.
 It holds that the cardinality and weight of $X^*(\mu,\delta)$ are

\[w(X^*(\mu,\delta)=|X^*(\mu,\delta)|=\delta^+\]
and its character is $\delta$. 

Since normality is  inherited from a space by its closed subspaces,  
the space $X^*(\mu,\delta)$ is  Dowker
whenever $X(\mu,\delta)$ is Dowker. 

We refer also to the scale spaces $X^*(\mu,\delta)$ 
as Rudin spaces or as Rudin scale-spaces and when they are normal, we refer also to them as Rudin Dowker spaces
or as Rudin Dowker scale-spaces.

For the purpose of finding  Rudin Dowker 
spaces on $\delta^+$, the choice of $\mu<\delta$ may be varied at will. If we find some
$\mu<\delta$ for which $X(\mu,\delta)$ is Dowker, then the scale-space $X^*(\mu,\delta)$
is Dowker on $\delta^+$. 

\begin{fact}[$\zfc$]
    For every singular cardinal $\delta$ of countable cofinality, if there exists some
    cardinal $\mu<\delta$ such that 
    the space $X(\mu,\delta)$ is normal, then there is a Rudin Dowker space on $\delta^+$.
\end{fact}

\subsection{Normality and nonnormality of Rudin spaces}
It turned out quite recently that normality cannot be proved in $\zfc$ for all 
Rudin spaces, relative to the consistency of large cardinal axioms.

Eisworth and Kojman~\cite{EisworthKojman2026}
showed that the pcf-theoretic condition which was used in \cite{Kojman2026}
is necessary. More generally, the  
following characterization was proved~\cite{EisworthKojman2026}:

\begin{theorem}[Eisworth--Kojman]\label{EKnormality}
  Let $\mu<\delta$ be infinite cardinals with
  $\cf(\delta)=\aleph_0$. Then the following conditions are equivalent:
  \begin{enumerate}
    \setlength{\itemsep}{0.35em}
    \item $X(\mu,\delta)$ is normal;
    \item $\max\pcf A<\delta$ for every nonempty countable set
      $A\subseteq\Reg\cap(\mu,\delta)$ with $\sup A<\delta$;
    \item $\pp(\nu)<\delta$ for every cardinal
      $\nu\in(\mu,\delta)$ with $\cf(\nu)=\aleph_0$.
  \end{enumerate}
\end{theorem}

Here $\pp$ denotes Shelah's pseudopower operation, (see ~\cite[Definition~1.4.2 and (1.4.7)]{Eisworth2023}). It should be
noted that if $X(\mu,\delta)$
is normal, it is  strongly collectionwise normal (see \cite{EKLM2026}).

The characterization does give many $\zfc$ cases of $\mu<\delta$ for
which $X(\mu,\delta)$ is a (collectionwise normal) Rudin Dowker space. For
example, $X(\mu,\delta)$ is Dowker if $\delta$ is strong limit, because strong limits
are closed under the $\pp$ operation. Also,  if
$\delta$ is the least singular cardinal of countable cofinality above
$\mu$, then in the interval $(\mu,\delta)$ there are no singular
cardinals at all, so $X(\mu,\delta)$ is normal. There are more cases 
which can be proved in $\zfc$ to produce a normal $X(\mu,\delta)$.  

On the other hand, to find a \emph{nonnormal} $X(\mu,\delta)$ it suffices to find
a single singular cardinal of countable cofinality $\nu$ in the interval $(\mu,\delta)$ for which $\pp(\nu)>\delta$.  Examples of such configurations 
are available in the classic models~\cite{Shelah1983,GitikMagidor1992} 
in which $\pp(\aleph_\omega)$ is arbitrarily large below $\aleph_{\omega_1}$. We consider
here only those models in which $\pp(\aleph_\omega)>\aleph_{\omega+\omega}$, that is, models in which $\pcf(\{\aleph_n\mid n<\omega\})\setminus \aleph_\omega$ is infinite. In all these models, the space $X(\aleph_0,\aleph_{\omega+\omega})$ is not normal.

However, these models still satisfy that for every $\delta<\aleph_{\omega_1}$ there is some $\mu<\delta$ 
for which  $X(\mu,\delta)$ is normal, because for every cardinal $\delta$ of cofinality $\omega$ there is some $\mu<\delta$ with  $\pp(\nu)<\delta$ for every singular $\nu\in (\mu,\delta)$  of countable cofinality~\cite{Gitik2026}. So the existence of  Rudin Dowker spaces on $\delta^+$ for such $\delta$  holds.

Does it then follow from  $\zfc$ that for every $\delta>\cf(\delta)=\aleph_0$ there is some $\mu<\delta$ such that
$X(\mu,\delta)$ is normal? If the answer is positive,  then the  following question would also get  a positive  answer:

\begin{question}\label{question}
    Is there a Rudin Dowker space in $\zfc$ on $\delta^+$ for every singular cardinal $\delta$
    with $\cf(\delta)=\omega$?
\end{question}

 But  normality of $X(\mu,\delta)$ for some $\mu<\delta$ cannot be proved 
  in $\zfc$ for all singular cardinals $\delta$ of cofinality $\omega$, unless large cardinal axioms are inconsistent.  Gitik and Magidor~\cite[\S2]{GitikMagidor1994} constructed a model
with  infinitely many singular cardinals $\nu<\lambda$
of countable cofinality satisfying $\pp(\nu)>\lambda$, for a fixed
cardinal $\lambda$. By choosing a strictly increasing $\omega$-sequence 
$\langle\nu_n\mid n<\omega\rangle$ of 
such
cardinals and letting $\delta$ be its supremum, we get that for every $\mu<\delta$
there are $\nu_n$s in the interval $(\mu,\delta)$ with $\pp(\nu_n)>\delta$, so by the
characterization, $X(\mu,\delta)$ is not normal for all choices of $\mu<\delta$.

 Gitik recently proved the  consistency of  even stronger
 configurations \cite{Gitik2020,Gitik2026PCF}, of  \emph{uncountable} increasing sequences of singulars
 of countable cofinality with the $\pp$ of each jumping over the supremum of the whole 
 sequence. In these models there are plenty of examples of ``bad'' $\delta$s.
 
 Thus, a positive answer to   Question \ref{question} above cannot pass through normality
 of  $X(\mu,\delta)$ for some $\mu$. Namely,

 \begin{fact}
     It is not possible to prove in $\zfc$ that for every
 $\delta>\cf(\delta)=\aleph_0$ there is some $\mu<\delta$ for which $X(\mu,\delta)$ is normal.
 \end{fact}

  So for the purpose of proving the existence of a Rudin Dowker space on $\delta^+$
  for every such $\delta$ a different route must be sought.

\subsection{The result}
We answer  Question \ref{question} completely and positively, in a wider generality,
without appealing to the normality of $X(\mu,\delta)$.

\begin{theorem}[Main theorem]\label{thm:main}
  Let $\mu<\delta$ be infinite cardinals with
  $\cf(\delta)=\aleph_0$. Then the  closed
  scale-subspace
  $X^*(\mu,\delta)\subseteq X(\mu,\delta)$  
  is a collectionwise normal Rudin  Dowker space of cardinality $\delta^+$
  (whether $X(\mu,\delta)$ is normal or not). 
  
  Consequently, for every singular 
  cardinal $\delta$ of cofinality $\aleph_0$,
  \[\langle X^*(\mu,\delta)\mid \mu<\delta \text{ is an infinite cardinal}\,\rangle\]
  is a sequence of closed, collectionwise normal, pairwise non-homeomorphic Rudin Dowker 
spaces, each of cardinality $\delta^+$.
\end{theorem}

The key point in the proof is to look at the closure of $X^*(\mu,\delta)$ in the bigger
space, $X'(\mu,\delta)$, in which $X(\mu,\delta)$ sits as a dense subspace (see definition in \ref{spaces} below). Choose some sequence of regular cardinals $\langle \kappa_n\mid n<\omega\rangle$ above $\mu$ with supremum $\delta$. This choice yields the following presentation of the homeomorphism type of $X'(\mu,\delta)$:

\[X'(\mu,\delta)=\{ x\in \prod_{n<\omega}(\kappa_n+1)\mid (\forall n<\omega)\,\cf(x(n))>\mu\}.
\]

The space $X'(\mu,\delta)$ is ultraparacompact, hence strongly collectionwise normal (see \cite{EKLM2026}).

The proof uses  a further refinement of the discrete-family reflection argument of~\cite{EKLM2026}, which follows
Hart's argument in~\cite{Hart-Notes}. There it was shown, from a pcf-theoretic condition
on $\mu$ and $\delta$ which is formally stronger than, though equivalent to (2) in Theorem \ref{EKnormality} above,
that for every discrete family $\mathcal H$ of subsets of $X(\mu,\delta)$
the family $\bar {\mathcal H}=\{\cl_{X'(\mu,\delta)}(H)\mid H\in \mathcal H\}$ is
discrete in $X'(\mu,\delta)$, by showing that for every $t\in X'(\mu,\delta)\setminus X(\mu,\delta)$
there is a basic open neighborhood $(g,t]$ of $t$ which meets at most one 
member of $\mathcal H$.

The refinement involves two steps. First, unlike $X(\mu,\delta)$,
the scale space $X^*(\mu,\delta)$ is \emph{not} dense in
$X'(\mu,\delta)$. For reflecting discrete families from $X^*(\mu,\delta)$ in $X'(\mu,\delta)$ we need to consider only the  boundary of  $X^*(\mu,\delta)$
in $X'(\mu,\delta)$,
and, as it turns out, the set
$\cl_{X'(\mu,\delta)}(X^*(\mu,\delta))\setminus X^*(\mu,\delta)$
has a particularly simple form.

Second, box closure is closely related to notion of an exact upper bound from 
pcf theory.
Lemma~\ref{lem:box-eub} shows that every closure point either is
equal modulo finite to a scale member represented in $X^*(\mu,\delta)$,
and hence already belongs to $X^*(\mu,\delta)$, or is an
\emph{exact upper bound} of a nonzero limit initial segment of the
continuous scale
$\overline f=\langle f_\alpha\mid\alpha<\delta^+\rangle$.
The cofinality bound for eubs~\cite{Kojman1998EUB} places an eub
of a proper limit initial segment in $X(\mu,\delta)$, and continuity
then places it in $X^*(\mu,\delta)$. An eub of the whole scale is
equal modulo finite to the diagonal $\Delta$.
Conversely, every finite modification of $\Delta$ belonging to
$X'(\mu,\delta)$ is a closure point, as shown in
Lemma~\ref{lem:boundary}. Thus
\[
  \cl_{X'(\mu,\delta)}(X^*(\mu,\delta))\setminus X^*(\mu,\delta)
  =\{t\in X'(\mu,\delta)\mid t=^*\Delta\}.
\]

For points $t$ which are almost equal to $\Delta$, the reflection argument is actually very easy and does not require any pcf assumptions. 

\medskip
To sum up: although $X(\mu,\delta)$ itself may be nonnormal, the closed scale space 
$X^*(\mu,\delta)\subseteq X(\mu,\delta)$ is sufficiently sparse 
so that the set of its accumulation points in $X'(\mu,\delta)$ is  small enough
to allow the scale space $X^*(\mu,\delta)$ to inherit collectionwise normality directly from  the ultraparacompact space $X'(\mu,\delta)$, without 
``seeing'' the potential obstructions to normality which may exist in the space  $X(\mu,\delta)$ which lies in the middle, between itself and $X'(\mu,\delta)$. 
It is somewhat amusing  that both the obstructions to normality 
(see the proof in \cite{EisworthKojman2026})
and the path to overcome them  come from pcf scales.

\section{Notation and preliminaries}

\subsection{Scales}
\label{sec:setup}

Fix infinite cardinals $\mu<\delta$ with $\cf(\delta)=\aleph_0$, and
put $\lambda=\delta^+$. By Shelah's presentation of successors theorem, as
recalled in~\cite[\S1.4, p.~1658]{Eisworth2023}, choose a strictly
increasing sequence
$\overline\kappa=\langle\kappa_n\mid n<\omega\rangle$ of regular
cardinals such that
\[
  \mu^+<\kappa_0,\qquad
  \sup_{n<\omega}\kappa_n=\delta,\qquad
  \tcf\left(\prod_{n<\omega}\kappa_n,<^*\right)=\lambda.
\]
For ordinal-valued functions on $\omega$, the relations $<$ and $\le$
mean pointwise comparison; $<^*$, $\le^*$, and $=^*$ mean the
corresponding relations outside a finite set of coordinates.

\subsection{The spaces and their neighborhoods}\label{spaces}

Give $\prod_{n<\omega}(\kappa_n+1)$ the box topology, with each factor
carrying its order topology. Write

All subspaces carry the inherited topology. For $g<t$, put
\[
  (g,t]_Y=\{y\in Y\mid g<y\le t\}.
\]
These sets form a neighborhood base at $t\in Y$. When working in a
subspace $Z\subseteq Y$, write $(g,t]_Z=(g,t]_Y\cap Z$.

It was shown in~\cite{EKLM2026} that the homeomorphism types of the pairs
of spaces $(X'(\mu,\delta),X(\mu,\delta))$
  do not depend on the choice of a sequence 
$\overline \kappa=\langle\kappa_n\mid n<\omega\rangle$ of regular cardinals, all 
larger than $\mu$, with $\sup\overline \kappa=\delta$. Therefore the use of
the notation $X(\mu,\delta)$ and $X'(\mu,\delta)$ is justified. 

The space $Y$ is ultraparacompact~\cite{EKLM2026}, hence collectionwise normal.

Recall that a family $\mathcal H$ of subsets of a space $X$ is \emph{discrete} if
every point in $X$ has a neighborhood which meets at most one member of
$\mathcal H$. A family $\mathcal H\subseteq \mathcal P(X)$ is discrete if and only if
the indexed family
$\langle\cl_X(H)\mid H\in\mathcal H\rangle$ is discrete.
A $T_1$-space $X$ is \emph{collectionwise normal} if and only if
for every discrete family $\mathcal H$ of sets of $X$ there is a
pairwise disjoint family of open subsets of $X$,
$\{u_H\mid H\in \mathcal H\}$, with $H\subseteq u_H$ for
all $H\in \mathcal H$.  Equivalently, every pairwise disjoint family 
$\mathcal H$ with the property that the union of each of its subfamilies is closed
can be separated by pairwise disjoint open sets; see
\cite[p.~176]{Bing1951}.

Membership in $X$, among points of $Y$, is invariant under finite
modifications. Indeed, finitely many additional coordinate cofinalities
are bounded by finitely many of the cardinals $\kappa_n$, and hence
can be absorbed into one bound $\kappa_m$.

Let
\[
  \Delta(n)=\kappa_n\quad(n<\omega).
\]

We also denote 

\[
  E_\Delta=\{t\in Y\mid t=^*\Delta\}.\]

Since the $\kappa_n$ are unbounded in $\delta$, it holds that 
$E_\Delta\cap X=\emptyset$.

\subsection{Exact upper bounds and continuity}

We use the convention of~\cite[Definition~1, p.~269]{Kojman1998EUB}.
An \emph{exact upper bound}, or \emph{eub}, of a family $F$ of
ordinal-valued functions is a function $t$ such that
\[
  (\forall f\in F)\ f\le^*t \text{ and }
  g<^*t\ \Longrightarrow\ (\exists f\in F)\ g<^*f.
\]
For a $<^*$-increasing sequence with no last member, the upper-bound
condition implies that every member is strictly below $t$ modulo
finite. An eventually positive eub is a least upper bound modulo finite.
In particular, eventually positive eubs are unique modulo finite
\cite[\S2.1, p.~269]{Kojman1998EUB}.

Choose a $<^*$-increasing cofinal scale
\[
  \overline f=\langle f_\alpha\mid\alpha<\lambda\rangle
  \subseteq\prod_{n<\omega}\kappa_n.
\]
By the usual continuous-scale normalization, we may require that whenever
$\alpha<\lambda$ has uncountable cofinality and
$\overline f\restriction\alpha$ has an eub, $f_\alpha$ is itself an
eub of that initial segment; compare~\cite[Claim~3, p.~2461]{KojmanShelah1998}.
This normalization chooses an eub at a limit stage when one exists,
and otherwise chooses a sufficiently high member of an original scale.
The successor stages ensure cofinality. An eub of a proper initial
segment can be represented in $\prod_n\kappa_n$, since that segment
has an upper bound there.

Define
\[
  S=X^*(\mu,\delta)=\{x\in X\mid (\exists\alpha<\lambda)\ x=^*f_\alpha\}.
\]
The restriction to finite modifications \emph{belonging to $X$} is
part of this definition. We use the result of~\cite{EKLM2026} that
\begin{equation}\label{eq:known-scale-properties}
  |S|=\lambda\text{ and }
  S\text{ is not countably paracompact}.
\end{equation}
 The negation of countable paracompactness is witnessed 
by the vanishing sequence of closed subsets  
\[D_n=\{x\in S\mid (\exists m\ge n)\, x(m)=\kappa_n\}.\]

The closedness of $S$ in $X$ was proved in~\cite{EKLM2026} but   will also follow directly
from the argument below.
\section{Proofs}
\subsection{The closure of the scale space in \texorpdfstring{$X'(\mu,\delta)$}{X'(mu, delta)}}

We start by writing out an obvious fact: 

\begin{lemma}\label{lem:diagonal-eub}
  The diagonal function $\Delta$ is an eub of the entire scale
  $\overline f$.
\end{lemma}

\begin{proof}
  Every $f_\alpha$ is pointwise below $\Delta$. If $g<^*\Delta$,
  modify $g$ at finitely many coordinates to obtain a member of
  $\prod_n\kappa_n$. Cofinality of the scale then gives
  $g<^*f_\alpha$ for some $\alpha<\lambda$.
\end{proof}


The following lemma sets the link between the topology and the
order structure of the scale. It applies to any collection of finite
modifications of scale members, even when some indices are not
represented in that collection.

\begin{lemma}[Box closure and eubs]\label{lem:box-eub}
  Let $T\subseteq Y$, and suppose that every member of $T$ is equal
  modulo finite to some $f_\alpha$. Set
  \[
    A_T=\{\alpha<\lambda\mid (\exists x\in T)\ x=^*f_\alpha\}.
  \]
  If $t\in\cl_Y(T)$, put
  \[
    J_t=\{\alpha\in A_T\mid f_\alpha\le^*t\}.
  \]
  Then $J_t\ne\emptyset$, and exactly one of the following cases
  occurs:
  \begin{enumerate}
    \item $J_t$ has a largest element $\beta$, and $t=^*f_\beta$;
    \item $J_t$ has no largest element, and $t$ is an eub of
      $\overline f\restriction\eta$, where $\eta=\sup J_t$ is a
      nonzero limit ordinal at most $\lambda$.
  \end{enumerate}
\end{lemma}

\begin{proof}
  For every $g<t$, choose $x\in T\cap(g,t]_Y$ and
  $\alpha\in A_T$ with $x=^*f_\alpha$. Then
  $g<^*f_\alpha\le^*t$. Thus
  \begin{equation}\label{eq:box-cofinality}
    (\forall g<t)(\exists\alpha\in J_t)\ g<^*f_\alpha.
  \end{equation}
  In particular, $J_t$ is nonempty.

  Suppose first that $\beta=\max J_t$. If $t\ne^*f_\beta$, then
  $f_\beta\le^*t$ implies that
  \[
    B=\{n<\omega\mid f_\beta(n)<t(n)\}
  \]
  is infinite. Define $g(n)=f_\beta(n)$ for $n\in B$ and $g(n)=0$
  otherwise. Then $g<t$, since every coordinate of $t$ is positive.
  Equation~\eqref{eq:box-cofinality} gives $\alpha\in J_t$ with
  $g<^*f_\alpha$. But $\alpha\le\beta$, so
  $f_\alpha\le^*f_\beta$, contradicting $g=f_\beta$ on $B$.
  Hence $t=^*f_\beta$.

  Suppose next that $J_t$ has no largest element, and put
  $\eta=\sup J_t$. For every $\alpha<\eta$, choose
  $\gamma\in J_t$ above $\alpha$. Then
  \[
    f_\alpha<^*f_\gamma\le^*t.
  \]
  Thus $t$ is an upper bound of the full initial segment of length
  $\eta$. If $g<^*t$, change its finitely many exceptional coordinates
  to obtain $g'=^*g$ with $g'<t$ pointwise. By
  \eqref{eq:box-cofinality}, some $\gamma\in J_t$ satisfies
  $g=^*g'<^*f_\gamma$. Since $\gamma<\eta$, this proves exactness.
\end{proof}

We next record the elementary bound on coordinate cofinalities of an
eub. For uncountable sequence cofinality, this is the observation
immediately following Lemma~9 in~\cite[\S2.2, p.~271]{Kojman1998EUB}.
The direct proof also covers countable sequence cofinality.

\begin{lemma}[Cofinalities below an eub]\label{lem:eub-cofinalities}
  Let $\eta>0$ be a  limit ordinal, let
  $\overline u=\langle u_\alpha\mid\alpha<\eta\rangle$ be $<^*$-increasing,
  and let $t$ be an eub of $\overline u$ with $t(n)>0$ for every $n$.
  Put $\theta=\cf(\eta)$. Then
  \[
    \{n<\omega\mid\cf(t(n))>\theta\}\text{ is finite}.
  \]
\end{lemma}

\begin{proof}
  Choose a cofinal sequence
  $\langle\alpha_\xi\mid\xi<\theta\rangle$ in $\eta$, and
  suppose that $B=\{n\mid\cf(t(n))>\theta\}$ is infinite. For
  $n\in B$, let
  \[
    g(n)=\sup\bigl(\{u_{\alpha_\xi}(n)\mid
                \xi<\theta,\ u_{\alpha_\xi}(n)<t(n)\}
                \cup\{0\}\bigr),
  \]
  and put $g(n)=0$ for $n\notin B$. Since
  $\cf(t(n))>\theta$ on $B$, we have $g<t$.

  Each $u_{\alpha_\xi}<^*t$, because the increasing sequence has no
  last member. Consequently, for every $\xi<\theta$ and all but
  finitely many $n\in B$,
  \[
    u_{\alpha_\xi}(n)\le g(n).
  \]
  Hence $g\not<^*u_{\alpha_\xi}$ for every $\xi<\theta$.
  Since the selected indices are cofinal in $\eta$, this contradicts
  exactness of $t$.
\end{proof}

\begin{lemma}[Approximation below the diagonal]
  \label{lem:diagonal-approximation}
  For every $g\in\prod_{n<\omega}\kappa_n$, there is
  $p\in S\cap\prod_{n<\omega}\kappa_n$ such that $g<p$ pointwise.
  Moreover, $p$ can be chosen with
  $\cf(p(n))=\mu^+$ for every $n<\omega$ and such that $p$ is a point of local
  character $\mu^+$ in $S$.
\end{lemma}

\begin{proof}
  Put $\tau=\mu^+<\kappa_0$. Recursively choose strictly increasing
  indices $\alpha_\xi<\lambda$ and functions
  $h_\xi\in\prod_n\kappa_n$, for $\xi<\tau$, such that
  \[
    h_\xi=^*f_{\alpha_\xi},\qquad
    g<h_\xi,\qquad h_\zeta<h_\xi\quad(\zeta<\xi).
  \]
  At stage $\xi$, the pointwise supremum of $g$ and the preceding
  functions is still in the product, since
  $\xi<\tau<\kappa_n=\cf(\kappa_n)$ for every $n$.
  Choose a scale term above this bound modulo finite and with index
  above all previously chosen indices. Changing finitely many
  coordinates gives the required pointwise inequalities.

  Let
  \[
    \eta=\sup_{\xi<\tau}\alpha_\xi<\lambda,\qquad
    p(n)=\sup_{\xi<\tau}h_\xi(n).
  \]
  Then $\cf(\eta)=\tau$, and for every $n$,
  $p(n)<\kappa_n$ and $\cf(p(n))=\tau$.
  The function $p$ is an eub of
  $\overline f\restriction\eta$. Indeed, it bounds that initial
  segment modulo finite. If $u<^*p$, each of the countably many
  nonexceptional coordinates of $u$ lies below some $h_\xi$;
  regularity and uncountability of $\tau$ give one $\xi<\tau$
  with $u<^*h_\xi=^*f_{\alpha_\xi}$.
  By continuity, $f_\eta$ is also an eub of that initial segment,
  so $p=^*f_\eta$. Since $p\in X_0$, we have $p\in S$.

  The point $p$ is not isolated in $S$ and $\cf(p(n))=\mu^+$ for all $n$. 
  The local character of $p$ in $S$ is thus $\cf(\prod_n p(n),<)=\mu^+$.
\end{proof}

\begin{lemma}[The boundary of the scale space]\label{lem:boundary}
  For the continuous scale space $S$, it holds that
  \[
    \cl_Y(S)=S\cup E_\Delta.
  \]
  In particular, $S$ is closed in $X$, and
  \[
    \cl_Y(S)\setminus S=\cl_Y(S)\setminus X=E_\Delta.
  \]
\end{lemma}

\begin{proof}
  Fix $t\in\cl_Y(S)$, and apply Lemma~\ref{lem:box-eub} with $T=S$.
  If $J_t$ has a largest element $\beta$, then $t=^*f_\beta$.
  Since $\beta$ is represented by a point of $S\subseteq X$ and
  membership in $X$ is invariant under finite modifications within
  $Y$, we have $t\in S$.

  Otherwise, $t$ is an eub of
  $\overline f\restriction\eta$, where $\eta=\sup J_t$ is a limit
  ordinal at most $\lambda$.
  Suppose first that $\eta<\lambda=\delta^+$, and put
  $\theta=\cf(\eta)$. The regular cardinal $\theta$ is less than
  $\delta$, since $\delta$ is singular. By
  Lemma~\ref{lem:eub-cofinalities}, $\cf(t(n))\le\theta$ for all
  but finitely many $n$. The remaining finitely many cofinalities
  are also below $\delta$, since $\cf(t(n))\le\kappa_n<\delta$.
  Together with $\theta$, they are bounded by some $\kappa_m$.
  Hence $t\in X_m\subseteq X$.
  Moreover, $t\in Y$ implies $\theta>\mu\ge\aleph_0$.
  Continuity therefore makes $f_\eta$ an eub of the same initial
  segment. By uniqueness of eubs modulo finite, $t=^*f_\eta$, so
  $t\in S$.

  Finally, if $\eta=\lambda$, then $t$ and $\Delta$ are eubs of the
  entire scale, by Lemma~\ref{lem:diagonal-eub}. Thus $t=^*\Delta$.
  This proves $\cl_Y(S)\subseteq S\cup E_\Delta$.

  For the reverse inclusion, fix $t\in E_\Delta$ and $g<t$.
  Then $g\in\prod_n\kappa_n$, so
  Lemma~\ref{lem:diagonal-approximation} gives
  $p\in S\cap\prod_n\kappa_n$ with $g<p$.
  On the finite set of coordinates where $t(n)\ne\kappa_n$,
  replace $p(n)$ by $t(n)$, obtaining $q$.
  Since $q\in Y$ and $q=^*p$, we have $q\in S$.
  Also $g<q\le t$, so every basic neighborhood of $t$ meets $S$.
  Thus $E_\Delta\subseteq\cl_Y(S)$.
  Since $E_\Delta\cap X=\emptyset$, the equality also proves
  closedness in $X$ and the asserted identities for the boundary.
\end{proof}

\begin{remark}
  The boundary conclusion
  $\cl_Y(S)\setminus X\subseteq E_\Delta$ does not itself require
  continuity: a proper limit initial segment in the second case of
  Lemma~\ref{lem:box-eub} already yields $t\in X$ by
  Lemma~\ref{lem:eub-cofinalities}. In the maximal-index case,
  membership in $X$ follows from finite-modification invariance.
  Continuity identifies the remaining closure points in $X$ as
  members of $S$.
\end{remark}

\subsection{Reflection at the diagonal}

The following argument concerns discrete families in
the whole space $X$ and does not use a scale. It is the diagonal case
of the discrete-family reflection argument in~\cite{EKLM2026}.
We give a direct proof here: at a finite modification of $\Delta$,
the finite initial coordinates and the regular tail coordinates can
be handled by an explicit recursion. Those who don't like elementary submodels can 
read the first proof. There is also an elementary submodels proof for 
those who prefer this language. 

\begin{lemma}\label{lem:P-space}
  An  intersection of at most $\mu$ neighborhoods of a point $t\in Y$ is
  a neighborhood of $t$.
\end{lemma}

\begin{proof}
  Given neighborhoods $U_j$ of $t$ for $j<\mu$, choose
  $(g_j,t]_Y\subseteq U_j$. For every $n$, put
  $g(n)=\sup_{j<\omega}g_j(n)$. Since
  $\cf(t(n))>\mu$, we have $g<t$, and
  $(g,t]_Y\subseteq\bigcap_{j<\mu}U_j$.
\end{proof}

\begin{lemma}[Reflection at finite modifications of the diagonal]
  \label{lem:diagonal-reflection}
  Suppose $\mathcal H$ is a discrete family of subsets of $X$, and
  $t\in E_\Delta$. Then $t$ has an open neighborhood in $Y$ meeting
  at most one member of $\mathcal H$.
\end{lemma}

\begin{proof} This proof resembles the proof in \cite{Kojman2026}.
Another proof with elementary submodels, similar to the proof from \cite{EKLM2026}
appears immediately below it. 

  Suppose, towards a contradiction, that every neighborhood of $t$
  meets at least two distinct members of $\mathcal H$.

  First choose $m<\omega$ such that every neighborhood of $t$ meets
  $H\cap X_m$ for at least two distinct $H\in\mathcal H$.
  Such an $m$ exists: otherwise, for each $m$, choose a neighborhood
  $U_m$ meeting at most one member of the indexed family
  $\langle H\cap X_m\mid H\in\mathcal H\rangle$.
  By Lemma~\ref{lem:P-space}, $\bigcap_m U_m$ is a neighborhood of
  $t$. If it met two distinct members $H,K$ of $\mathcal H$, choose
  corresponding points $x\in H$ and $y\in K$ in that intersection.
  Since the $X_m$ increase and cover $X$, both points belong to a
  common $X_m$, contradicting the choice of $U_m$.

  Fix this $m$, choose $N>m$ such that $t(n)=\kappa_n$ for all
  $n\ge N$, and put $\theta=\kappa_{N-1}$. Then $\theta$ is
  regular and uncountable,
  \[
    t(n)\le\kappa_n\le\theta\quad(n<N),\qquad
    \theta<\kappa_n\quad(n\ge N).
  \]
  The set $\prod_{n<N}t(n)$ has cardinality at most $\theta$.
  Choose a sequence
  \[
    \langle a_\xi\mid\xi<\theta\rangle
    \quad\text{in}\quad\prod_{n<N}t(n)
  \]
  in which every member of this finite product occurs cofinally
  often.

  Recursively choose pairs $x_\xi,y_\xi\in X_m$, for
  $\xi<\theta$, belonging to distinct members of $\mathcal H$.
  At stage $\xi$, define
  \[
    g_\xi(n)=
    \begin{cases}
      a_\xi(n),&n<N,\\[2mm]
      \displaystyle\sup_{\zeta<\xi}
        \max\{x_\zeta(n),y_\zeta(n)\},&n\ge N.
    \end{cases}
  \]
  For $n\ge N$, every value of a previously selected point is
  strictly below $\kappa_n$: equality would give coordinate
  cofinality $\kappa_n>\kappa_m$, contrary to membership in $X_m$.
  Regularity of $\kappa_n$ and $\xi<\theta<\kappa_n$ therefore give
  $g_\xi(n)<\kappa_n=t(n)$. Thus $g_\xi<t$.
  By the choice of $m$, we may select
  \[
    x_\xi,y_\xi\in(g_\xi,t]_Y\cap X_m
  \]
  from distinct members of $\mathcal H$.

  For each $n\ge N$, the two coordinate sequences interleave
  strictly:
  \[
    \max\{x_\zeta(n),y_\zeta(n)\}
    <\min\{x_\xi(n),y_\xi(n)\}
    \qquad(\zeta<\xi<\theta).
  \]
  In particular, they have the same supremum. Define
  \[
    p(n)=
    \begin{cases}
      t(n),&n<N,\\[2mm]
      \displaystyle\sup_{\xi<\theta}x_\xi(n)
       =\sup_{\xi<\theta}y_\xi(n),&n\ge N.
    \end{cases}
  \]
  For $n\ge N$, we have $p(n)<\kappa_n$ and
  $\cf(p(n))=\theta$. For $n<N$, we have
  $\mu<\cf(p(n))=\cf(t(n))\le\theta$. Consequently
  $p\in X_{N-1}\subseteq X$.

  Every neighborhood of $p$ meets two distinct members of
  $\mathcal H$. Indeed, let $(h,p]_X$ be a basic neighborhood, with
  $h<p$. Since there are only countably many tail coordinates and
  $\theta$ is regular uncountable, there is $\xi_0<\theta$ such that
  \[
    h(n)<x_\xi(n),y_\xi(n)
    \qquad(n\ge N,\ \xi_0\le\xi<\theta).
  \]
  Choose $\xi\ge\xi_0$ for which $a_\xi=h\restriction N$.
  Then $h(n)<x_\xi(n),y_\xi(n)$ also for $n<N$.
  Both selected points are at most $p$ pointwise, so
  \[
    x_\xi,y_\xi\in(h,p]_X.
  \]
  They belong to distinct members of $\mathcal H$, contradicting
  discreteness at $p$.
\end{proof}

\subsection{An elementary-submodel proof of reflection}
\label{subsec:model-reflection}

We give an alternative proof of Lemma~\ref{lem:diagonal-reflection}
using the elementary-submodel method of~\cite{EKLM2026}.
At a finite modification of the diagonal, the coordinates of small
cofinality form a finite set. This is the special feature that removes
the pcf hypothesis needed in the general reflection argument.

\begin{proof}[Alternative proof of
  Lemma~\ref{lem:diagonal-reflection}]
  Suppose that every neighborhood of $t\in E_\Delta$ meets at
  least two distinct members of the discrete family $\mathcal H$.

  As in the preceding proof, there is $m<\omega$ such that every
  neighborhood of $t$ meets $H\cap X_m$ for at least two distinct
  $H\in\mathcal H$. Indeed, otherwise choose, for each $m$, a
  neighborhood meeting at most one member of the indexed family
  $\langle H\cap X_m\mid H\in\mathcal H\rangle$. Their intersection
  is a neighborhood by Lemma~\ref{lem:P-space}. Since the $X_m$
  increase and cover $X$, this intersection meets at most one
  member of $\mathcal H$, a contradiction.

  Choose $N>m$ such that $t(n)=\kappa_n$ for all $n\ge N$, and
  put $\theta=\kappa_{N-1}$. Thus $\theta$ is regular uncountable,
  \[
    t(n)\le\theta\quad(n<N),\qquad
    \theta<\kappa_n=t(n)\quad(n\ge N).
  \]

  Fix a sufficiently large regular cardinal $\Theta$, and choose
  a continuous increasing elementary chain
  \[
    \langle M_\xi\mid\xi\le\theta\rangle,\qquad
    M_\xi\prec\langle H(\Theta),\in\rangle,
  \]
  such that
  \[
    |M_\xi|=\theta,\qquad
    \theta\subseteq M_0,\qquad
    \mathcal H,t,X_m,N,\theta\in M_0,
  \]
  and, for every $\xi<\theta$,
  \[
    \langle M_\zeta\mid\zeta\le\xi\rangle\in M_{\xi+1}.
  \]
  Such a chain is obtained by taking an elementary hull at each
  successor stage containing all elements of the preceding model
  together with the preceding chain, and taking unions at limit
  stages. In particular, $M_\xi\in M_{\xi+1}$.

  For $\xi\le\theta$, define the characteristic function
  \[
    \chi_\xi(n)=\sup(M_\xi\cap t(n)).
  \]
  Since $\theta\subseteq M_0$, and every $t(n)$ is a limit ordinal,
  we have
  \[
    \chi_\xi(n)=t(n)\qquad(n<N).
  \]
  For $n\ge N$, regularity of $\kappa_n$ and
  $|M_\xi|=\theta<\kappa_n$ give
  \[
    \chi_\xi(n)<\kappa_n=t(n).
  \]
  Moreover, $\chi_\xi\in M_{\xi+1}$ for $\xi<\theta$, because
  this function is definable from $M_\xi$ and $t$.
  Consequently, for $n\ge N$, the ordinal
  $\chi_\xi(n)+1$ belongs to $M_{\xi+1}\cap\kappa_n$, and hence
  \[
    \chi_\xi(n)<\chi_{\xi+1}(n).
  \]
  At limit stages the characteristic functions are continuous
  pointwise, by continuity of the elementary chain.

  Put $p=\chi_\theta$. For $n<N$ we have $p(n)=t(n)$, whereas
  for $n\ge N$,
  \[
    p(n)=\sup_{\xi<\theta}\chi_\xi(n)<\kappa_n,
    \qquad \cf(p(n))=\theta.
  \]
  Thus
  \[
    \mu<\cf(p(n))\le\theta=\kappa_{N-1}
    \qquad(n<\omega),
  \]
  so $p\in X_{N-1}\subseteq X$.

  We show that every neighborhood of $p$ meets two distinct
  members of $\mathcal H$. Let $(h,p]_X$ be a basic neighborhood,
  with $h<p$. Since $\theta$ is regular uncountable, there is
  $\xi<\theta$ such that
  \[
    h(n)<\chi_\xi(n)\qquad(n\ge N).
  \]
  Here we use that there are only countably many coordinates.
  The finite function $h\restriction N$ belongs to $M_0$:
  all its values are below $\theta$, and elementary submodels
  are closed under forming finite tuples.

  Define
  \[
    g(n)=
    \begin{cases}
      h(n),&n<N,\\
      \chi_\xi(n),&n\ge N.
    \end{cases}
  \]
  Then $g\in M_{\xi+1}$ and $h\le g<t$.
  By the choice of $m$, there are distinct $H_0,H_1\in\mathcal H$
  and points $x_0,x_1$ satisfying
  \[
    x_i\in H_i\cap X_m,\qquad g<x_i\le t
    \qquad(i<2).
  \]
  All parameters of this assertion belong to $M_{\xi+1}$.
  By elementarity, we may choose the witnesses
  $H_0,H_1,x_0,x_1$ in $M_{\xi+1}$.

  For $n<N$, we have $x_i(n)\le t(n)=p(n)$. For $n\ge N$,
  membership in $X_m$ implies $x_i(n)<\kappa_n$, since
  $\kappa_m<\kappa_n$. Also,
  \[
    x_i(n)\in M_{\xi+1}\cap\kappa_n,
  \]
  and therefore
  \[
    x_i(n)\le\chi_{\xi+1}(n)\le p(n).
  \]
  It follows that $h<x_i\le p$ for $i<2$.
  Thus $(h,p]_X$ meets the two distinct members $H_0,H_1$ of
  $\mathcal H$, contradicting discreteness at $p$.
\end{proof}

\begin{remark}
  In the proof of~\cite{EKLM2026}, the pcf hypothesis supplies a small
  cofinal family in the product over the coordinates of small
  cofinality. Here those coordinates are exactly $n<N$, and every
  tuple below $t\restriction N$ already belongs to $M_0$.
  No closure under countable sequences is required of the models:
  the arbitrary function $h$ need not belong to any $M_\xi$.
  Its finite initial segment belongs to $M_0$, while a single
  characteristic function dominates its tail by regularity of
  $\theta$. The characteristic function itself belongs to
  $M_{\xi+1}$ by definability from $M_\xi$ and $t$.
\end{remark}

\subsection{Collectionwise normality and the main theorem}

\begin{theorem}[Reflection for the scale space]\label{thm:reflection}
  If $\mathcal H$ is a discrete family of subsets of $S$, then
  \[
    \{\cl_Y(H)\mid H\in\mathcal H\}
  \]
  is a discrete family in $Y$.
\end{theorem}

\begin{proof}
  Since $S$ is closed in $X$ by Lemma~\ref{lem:boundary}, the family
  $\mathcal H$ is also discrete when regarded as a family of subsets
  of $X$. Fix $t\in Y$.

  If $t\in X$, lift a neighborhood witnessing discreteness in $X$
  to an open neighborhood in $Y$. If $t\notin\cl_Y(S)$, choose a
  neighborhood disjoint from $S$. In the remaining case,
  $t\in\cl_Y(S)\setminus X$, Lemma~\ref{lem:boundary} gives
  $t=^*\Delta$, so Lemma~\ref{lem:diagonal-reflection} supplies
  a neighborhood meeting at most one member of $\mathcal H$.

  Thus every point of $Y$ has an open neighborhood $U$ meeting at
  most one member of $\mathcal H$. The same $U$ meets at most one
  of their closures: if an open set meets $\cl_Y(H)$, then it meets
  $H$.
\end{proof}

\begin{corollary}\label{cor:cwn}
  Every discrete family of subsets of $S$ has a discrete family of
  pairwise disjoint clopen expansions in $S$. In particular, $S$ is
  collectionwise normal.
\end{corollary}

\begin{proof}
  Let $\mathcal H$ be a discrete family of subsets of $S$.
  By Theorem~\ref{thm:reflection}, its closures in $Y$ form a
  discrete family. Cover $Y$ by open sets each meeting at most one
  of these closures. Since $Y$ is ultraparacompact, this cover has
  a refinement that is a partition $\mathcal P$ of $Y$ into clopen
  sets. For each $H\in\mathcal H$, let
  \[
    V_H=\bigcup\{P\in\mathcal P\mid P\cap\cl_Y(H)\ne\emptyset\}.
  \]
  No member of $\mathcal P$ meets two different closures, so the
  $V_H$ are pairwise disjoint. Each $V_H$ is clopen: its complement
  is the union of the remaining partition cells. Moreover, the
  family $\{V_H\mid H\in\mathcal H\}$ is discrete, since each
  point belongs to a partition cell meeting at most one of its
  members. Finally, $H\subseteq V_H$, and the sets $V_H\cap S$
  give the required expansions in $S$.
\end{proof}

\begin{proof}[Proof of Theorem~\ref{thm:main}]
  The space $S$ is closed in $X$ by Lemma~\ref{lem:boundary} and
  collectionwise normal by Corollary~\ref{cor:cwn}.
  By~\eqref{eq:known-scale-properties}, it has cardinality
  $\lambda=\delta^+$ and is not countably paracompact. Being a
  subspace of a Hausdorff box product, it is Hausdorff. Dowker's
  characterization~\cite{Dowker1951} therefore makes $S$ a Dowker
  space. This proves the assertion for every infinite $\mu<\delta$.

  The fact  that  $\mu_0<\mu_1<\delta$  give non-homeomorphic $X^*(\mu_i,\delta)$ for $i<2$, follows from the following two simple facts: $X^*(\mu_1,\delta)$ has no points of
  character $(\mu_0)^+$ because the intersection of $(\mu_0)^+$ subsets of $X^*(\mu_1,\delta)$ is open, so a point of character $(\mu_0)^+$ is isolated. But $X^*(\mu_0,\delta)$ does contain points of local character $(\mu_0)^+$ by Lemma \ref{lem:diagonal-approximation}.
\end{proof}

\section{Concluding remarks and some problems}
\label{sec:concluding}

The main theorem provides a closed, collectionwise normal Rudin Dowker
subspace inside \emph{every} $X(\mu,\delta)$ --- whether the latter is normal or not. 
This result provides  new $\zfc$ Rudin Dowker space on $\aleph_{\omega+\omega+1}$: all spaces
of the form $X^*(\aleph_n,\aleph_{\omega+\omega})$, whose corresponding $X(\aleph_n,\aleph_{\omega+\omega})$ are \emph{not} normal in $\zfc$ in the classic models with
large $\pp(\aleph_\omega)$. 
 
 But the \emph{existence} of a Rudin Dowker space on
$\aleph_{\omega+\omega+1}$ is not new: the space $X^*(\aleph_\omega,\aleph_{\omega+\omega})$ is  an example by \cite{EKLM2026}: because 
in the interval $(\aleph_\omega,\aleph_{\omega+\omega})$ ther are no singular cardinals at all, $X(\aleph_\omega,\aleph_{\omega+\omega})$ is normal in $\zfc$, so $X^*(\aleph_\omega,\aleph_{\omega+\omega})$ is a closed subspace of a normal space.

Normality of $X(\mu,\delta)$ is completely characterized by the behavior
of $\pp$ at singulars of countable cofinality in the interval $(\mu,\delta)$
~\cite{EisworthKojman2026}, and known consistency results \cite{Shelah1983,GitikMagidor1992} suffice to show
 that in the least case of $\mu=\aleph_0$ and $\delta=\aleph_{\omega+\omega}$ in which 
 the $\pp$ characterization of normality does follow trivially from $\zfc$, it consistently fails, so $X(\mu,\delta)$  is 
indeed consistently nonnormal.

The least singular of cofinality $\omega$ for which \cite{EKLM2026}
does not provide a Rudin Dowker space on $\delta^+$ is $\delta=\aleph_{\omega^2}$,
simply because no $\mu<\delta$ can be chosen so that that interval $(\mu,\delta)$
does not contain and singular cardinals of countable cofinality.

However, no known consistencey result shown demonstrates that 
$X(\mu,\aleph_{\omega^2})$ is nonnormal for all choices of
$\mu<\aleph_{\omega^2}$. It would be interesting to know if the new result, which
provides a Rudin Dowker space on $\aleph_{\omega^2+1}$ in $\zfc$ is necessary for this case. So we pose: 

\begin{problem}
    Is it consistent that for infinitely many $n<\omega$ it holds that 
    \[\pp(\aleph_{\omega\cdot n})>\aleph_{\omega^2}?\]
\end{problem}

The new result is necessary for  \emph{some} cardinals $\delta$. In  \cite{GitikMagidor1994,Gitik2020,Gitik2026PCF} there are $\delta$s for which 
$X(\mu,\delta)$ is  nonnormal for all choices of $\mu<\delta$, but these $\delta$s
are fairly large. 
So, even if the previous problem is not answered, the following is still interesting:

\begin{problem}
    Is the same true for a reasonably small $\delta$ of cofinality $\omega$ in place 
    of $\aleph_{\omega^2}$?
\end{problem}

\subsection{Topological pcf hypotheses}
In \cite[\S6]{Shelah420} and in \cite[\S1]{Shelah666} Shelah discusses various hypotheses in pcf theory. Hypothesis A from \cite[Hypothesis~6.1(A), p.~379]{Shelah420} is what is now known as $\ssh$. It says that $\pp(\delta)=\delta^+$ for every singular cardinal $\delta$. Rinot had already given a topological formulation of the $\ssh$ 
in \cite{Rinot}, see also \cite{FuchinoRinot2011}.

Hypothesis D in the same list  is what later became ``Shelah's Weak Hypothesis''.
It states that for every cardinal $\lambda$ the set $\{\mu<\lambda\mid \mu\text{ singular and } \pp(\mu)\ge \lambda\}$ is countable. 
The consistency of its negation was recently proved by 
Gitik \cite{Gitik2020}.

Let us propose the following ``Topological  Shelah Strong Hypothesis''
and the "Weak Topological Shelah Strong Hypothesis" which can fit into this list
between the $\ssh$ and a stronger version of the weak hypothesis, which Shelah did not
include in the list.

\begin{equation}\label{tssh}
\tag{TSSH}    (\forall \delta>\cf(\delta)=\aleph_0)(\forall \mu<\delta)\, X(\mu,\delta) \text{ is normal.}
\end{equation}
\medskip

\begin{equation}\label{wtssh}
\tag{WTSSH}    (\forall \delta>\cf(\delta)=\aleph_0)(\exists \mu<\delta)\, X(\mu,\delta) \text{ is normal.}
\end{equation}
\medskip

The first statement is equivalent to saying that the set of cardinals
between $\nu$ and $\pp(\nu)$ is finite for every singular $\nu$ of countable cofinality. It is a strict relaxation of
$\ssh$ coming from topology. 

The second is  equivalent, via the characterization of normality, to a  stronger form of the  Shelah Weak Hypothesis.  The consistency of its negation was established already in 
\cite{GitikMagidor1994}:

\begin{equation}
  \tag{*}
  (\forall \delta>\cf(\delta))\,
  \bigl|\{\nu<\delta\mid
    \nu>\cf(\nu)=\aleph_0\ \wedge\ \pp(\nu)\ge\delta\}\bigr|
  <\aleph_0.
\end{equation}

It would be interesting to see which possible patterns of violation of either of these two statements are consistent.

\subsection{Acknowledgments}
I thank Moti Gitik, Menachem Magidor and Saharon Shelah for their  explanations and answers to my questions
about the forcing models  \cite{GitikMagidor1992, Gitik2020,Gitik2026PCF,Shelah1983,Shelah420,Shelah666}.

\end{document}